\documentclass{amsart}

\title{Skew Zero Forcing Over Affine Geometry Suburbia}
\author{Dennis Hall, Carter V Oxford, Simon Pfeil, Jesse Taylor}
\date{May 2026}

\usepackage{amsmath}
\usepackage{amssymb}
\usepackage{pifont}

\usepackage{graphicx}
\usepackage{subcaption}

\usepackage{pgfplots}
\pgfplotsset{compat=1.18}
\usepackage{tikz}
\usetikzlibrary{calc,intersections,graphs, 3d}
\usetikzlibrary{graphs,positioning}
\usepackage{multicol}
\usepackage{tikz-3dplot}

\newtheorem{theorem}{Theorem}[section]
\newtheorem{proposition}[theorem]{Proposition}
\newtheorem{corollary}[theorem]{Corollary}

\newtheorem{definition}[theorem]{Definition}

\newtheorem{lemma}[theorem]{Lemma}

\newtheorem{example}{Example}

\definecolor{pfeil}{HTML}{1679c9}

\usepackage[colorinlistoftodos]{todonotes}

\usepackage[skins,breakable]{tcolorbox}

\newtcolorbox{pfeil-stblock}{
  blanker,
  breakable,
  parbox=false,
  finish={
    \draw[pfeil,line width=0.8pt]
      (frame.south west) -- (frame.north east);
    \draw[pfeil,line width=0.8pt]
      (frame.north west) -- (frame.south east);
  }
}

\begin{document}

\begin{abstract}
    Skew zero forcing (SZF), is an algorithmic game played on graphs in which vertices are filled according to a rule and depending on an initial coloring of the vertices. Occasionally, this game gives rise to a matroid on the vertices of the graph. We call a matroid SZF-realizable if it can be determined by some graph in this way. Considering the matroids generated from the affine linear independence of vectors over a finite field, we ask the following question: which of these affine matroids are SZF-realizable? This paper shows that most affine geometries are not SZF-realizable.
\end{abstract}

\maketitle

\section{Introduction to Skew Zero Forcing Matroids}

Throughout this paper, our terminology follows \cite{oxley}. We begin by defining the skew zero forcing (SZF) algorithm.

\subsection{The Forcing Algorithm}

\begin{enumerate}
    \item For a multigraph $G=(V,E)$, we establish a subset $A\subseteq V$ as the initial set of filled vertices.
    \item For all vertices $v\in V$, if $v$ has exactly one neighbor $b\not\in A$, fill $b$, and update $A$ so that $b\in A$. We call any vertices that are filled in this step {\it forced by $A$}.
    \item Repeat step (2) until no additional vertices are filled and added to A. This final set of vertices is denoted ${\rm scl}_G A$, and is called the {\it skew zero forcing closure of $A$}.
\end{enumerate}

Observe that ${\rm scl_G}$ is a function from $\mathcal{P}(V)$ to itself. When a vertex has a loop, we will consider that vertex to be a member of its own neighborhood; therefore, loops in the graph do affect the SZF algorithm. Note that multi-edges do not, as vertex neighborhoods do not keep track of incidence multiplicity. For an investigation of what happens when incidence multiplicity is considered, see \cite{trio}. Further, we highlight that this algorithm makes no distinction between the neighborhoods of filled and unfilled vertices. Consider the following example, with the initial filled set of vertices in blue and the forced vertices in orange:

\begin{figure}[h]
    \centering
    \caption{A graph with SZF applied to it}
    \vspace{5pt}
    \label{SZF graph}
    \begin{tikzpicture}[n/.style={circle, draw=black, thick, minimum size=1mm}]
    
        \node[n,fill=cyan] (v1) at (0,1) {};
        \node[n,fill=cyan] (v2) at (1,1.5) {};
        \node[n] (v3) at (2,1) {};
        \node[n] (v7) at (1,0.5) {};
        
        % Edges
        \draw (v1) -- (v2);
        \draw (v2) -- (v3);

        \draw (v1) -- (v7);
        \draw (v2) -- (v7);
        \draw (v3) -- (v7);

        \draw (v2) to[out=60,in=120,looseness=8] (v2);

        \draw[->] (2.5,1) -- (3.5,1);

        \node[n,fill=cyan] (v1) at (4,1) {};
        \node[n,fill=cyan] (v2) at (5,1.5) {};
        \node[n] (v3) at (6,1) {};
        \node[n,fill=orange] (v7) at (5,0.5) {};
        
        % Edges
        \draw (v1) -- (v2);
        \draw (v2) -- (v3);

        \draw (v1) -- (v7);
        \draw (v2) -- (v7);
        \draw (v3) -- (v7);

        \draw (v2) to[out=60,in=120,looseness=8] (v2);

        \draw[->] (6.5,1) -- (7.5,1);

        \node[n,fill=cyan] (v1) at (8,1) {};
        \node[n,fill=cyan] (v2) at (9,1.5) {};
        \node[n,fill=orange] (v3) at (10,1) {};
        \node[n,fill=orange] (v7) at (9,0.5) {};
        
        % Edges
        \draw (v1) -- (v2);
        \draw (v2) -- (v3);

        \draw (v1) -- (v7);
        \draw (v2) -- (v7);
        \draw (v3) -- (v7);

        \draw (v2) to[out=60,in=120,looseness=8] (v2);

    \end{tikzpicture}
\end{figure}
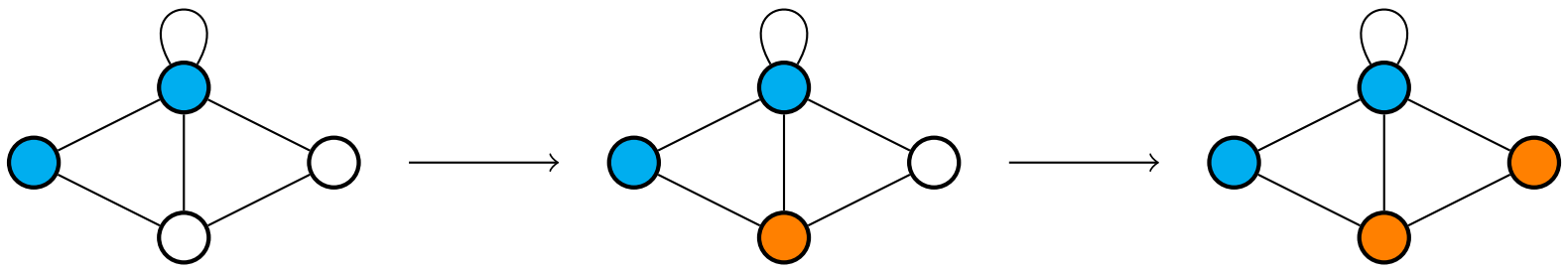

As shown in \cite{fickes}, the SZF algorithm on the vertices of a graph satisfies the definition of a closure operator, included here. 

\begin{definition} [Closure Operator]
    Let $S$ be a set, and let ${\rm cl}:\mathcal{P}(S)\rightarrow\mathcal{P}(S)$ be a function on the power set of $S$. Then ${\rm cl}$ is called a \emph{closure operator} if for all subsets $A$ and $B$ of $S$ the following conditions hold:
    \begin{enumerate}
        \item[(CL1)] $A\subseteq{\rm cl}(A)$
        \item[(CL2)] $A\subseteq B \implies {\rm cl}(A) \subseteq{\rm cl}(B)$
        \item[(CL3)] ${\rm cl}({{\rm cl} (A))}={\rm cl}(A)$
    \end{enumerate}
    \label{D.closure}
\end{definition}

In light of this, we will often refer to the SZF algorithm as \emph{SZF closure}. Under certain conditions, SZF closure will also satisfy the following property, sometimes called the Mac Lane - Steinitz exchange property \cite{oxley}.

\begin{definition} [Mac Lane - Steinitz Exchange Property]
    Let $S$ be a set, and let ${\rm cl}:\mathcal{P}(S)\rightarrow\mathcal{P}(S)$ be a closure operator. Then we say that ${\rm cl}$ \emph{satisfies the Mac Lane - Steinitz exchange property} if for all $A\in \mathcal{P}(S)$ and all $u,v\in A$ we have 
    $$v\in{\rm cl}({A\cup\{u\})}-{\rm cl} (A) \implies u\in{\rm cl}({A\cup\{v\}})-{\rm cl} (A).$$
\end{definition}

With this, we can provide the following definition of a matroid.

\begin{definition} [Matroid]
    Let $S$ be a set and let ${\rm cl}$ be a closure operator that satisfies the Mac Lane - Sterinitz exchange property. Then $(S,{\rm cl})$ is a  \emph{matroid}.
\end{definition}

\subsection{Matroidality}

In this section we establish the relationship between the graphs that give rise to matroids via SZF closure and the matroids that can be defined via SZF closure on some graph. We then introduce some relevant matroid terminology, and conclude with the statement of an essential theorem and corollary used to prove the main result.

% \begin{pfeil-stblock}

% \begin{definition} [SZF-matroidal]
%     A graph $G=(V,E)$ together with with the SZF closure algorithm is called SZF-matroidal if and only if the following are true:
%     \begin{enumerate}
%         \item $A\subseteq\overline A$
%         \item $A\subseteq B\subseteq V\implies\overline A\subseteq\overline B$
%         \item $\overline{\overline A}=\overline A$
%         \item $v\in\overline{A\cup\{u\}}-\overline A\implies u\in\overline{A\cup\{v\}}-\overline A, \forall u,v\in V$
%     \end{enumerate}
%     \label{matroidal}
% \end{definition}

% The first three conditions correspond to standard closure axioms. However, the fourth is a more restrictive argument, necessary to maintain the dependence structure of a matroid.

% \end{pfeil-stblock}

\begin{definition} [SZF-matroidal]
    Let $G$ be a graph. If $(V(G),{\rm scl}_G)$ is a matroid, then we say that $G$ is \emph{SZF-matroidal} and denote the associated matroid by $SZF(G)$.
\end{definition}

When the meaning is clear, we refer to such graphs as simply \emph{matroidal}. Conversely, we have the following:

\begin{definition} [SZF-realizable]
    A given matroid $M$ is \emph{SZF-realizable} if and only if there exists a graph $G$ such that $SZF(G) \cong M$.
\end{definition}

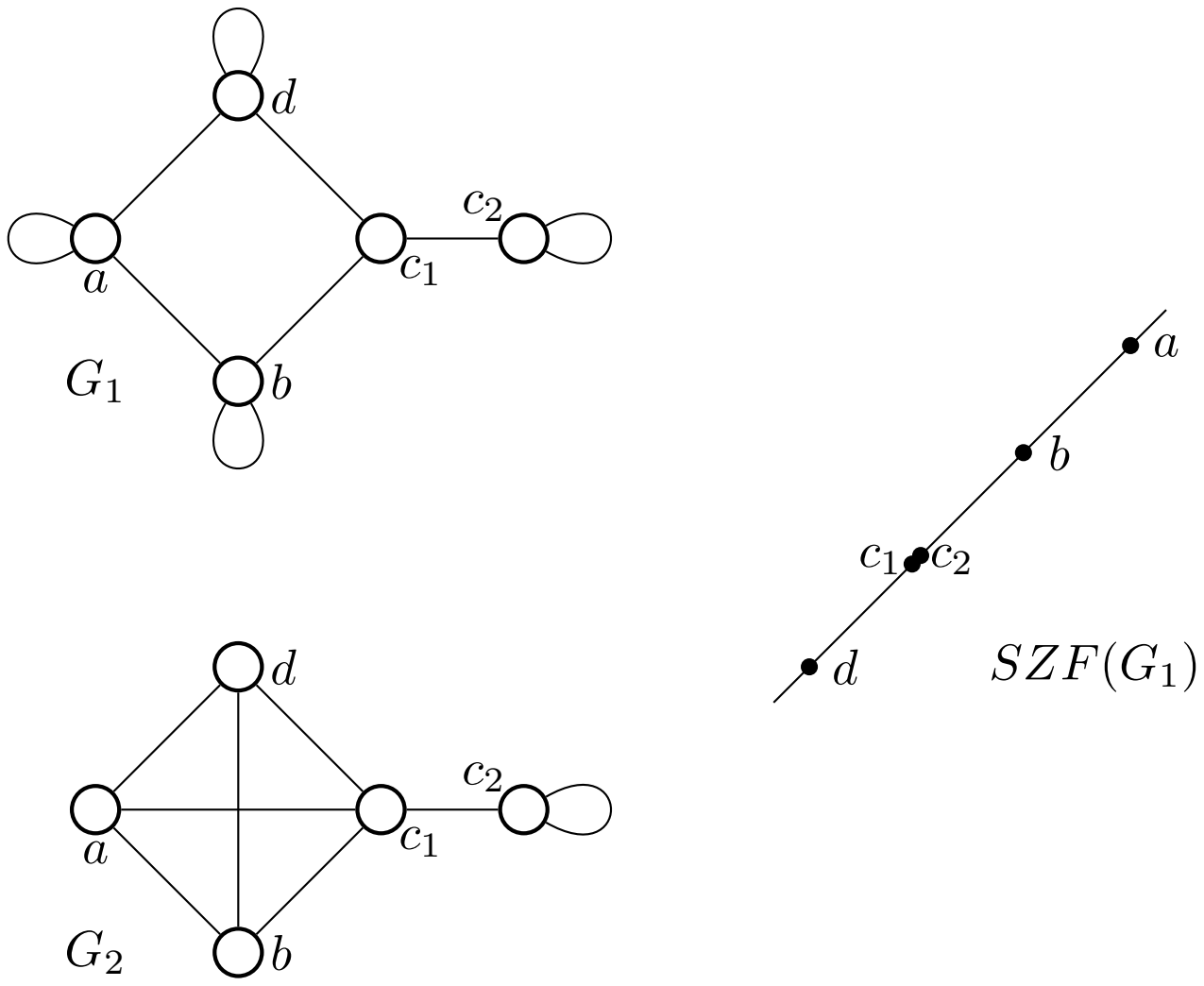
\begin{figure}[h]
    \centering
    \caption{Two graphs and their matroid representation}
    \vspace{5pt}
    \label{F.SZF graph matroid}
    \begin{tikzpicture}[n/.style={circle, draw=black, thick, minimum size=1mm}]
        \begin{scope}[shift={(0,2)}]
            \node[n] (v1) at (1,0) {};
            \node[n] (v2) at (2,1) {};
            \node[n] (v3) at (1,2) {};
            \node[n] (v4) at (0,1) {};
            \node[n] (v5) at (3,1) {};

            \node[right=1mm] at (v1) {$b$};
            \node[right=1mm] at (v3) {$d$};
            \node[below right] at (v2) {$c_1$};
            \node[above left] at (v5) {$c_2$};
            \node[below=1mm] at (v4) {$a$};
            
            % Edges
            \draw (v1) -- (v2);
            \draw (v2) -- (v3);
            \draw (v3) -- (v4);
            \draw (v4) -- (v1);
            \draw (v2) -- (v5);
        
            \draw (v5) to[out=-30,in=30,looseness=10] (v5);
            \draw (v1) to[out=240,in=300,looseness=10] (v1);
            \draw (v3) to[out=60,in=120,looseness=10] (v3);
            \draw (v4) to[out=150,in=210,looseness=10] (v4);

            \node (G1) at (0,0) {$G_1$};
        \end{scope}
        \begin{scope}[shift={(0,-2)}]
            \node[n] (v1) at (1,0) {};
            \node[n] (v2) at (2,1) {};
            \node[n] (v3) at (1,2) {};
            \node[n] (v4) at (0,1) {};
            \node[n] (v5) at (3,1) {};

            \node[right=1mm] at (v1) {$b$};
            \node[right=1mm] at (v3) {$d$};
            \node[below right] at (v2) {$c_1$};
            \node[above left] at (v5) {$c_2$};
            \node[below=1mm] at (v4) {$a$};
            
            % Edges
            \draw (v1) -- (v2);
            \draw (v2) -- (v3);
            \draw (v3) -- (v4);
            \draw (v4) -- (v1);
            \draw (v2) -- (v5);
            \draw (v4) -- (v2);
            \draw (v3) -- (v1);
        
            \draw (v5) to[out=-30,in=30,looseness=10] (v5);
            \node (G1) at (0,0) {$G_2$};
        \end{scope}
        \begin{scope}[shift={(5,0)}]
            \filldraw (0,0) circle (1.5pt);
            \filldraw (0.72,0.72) circle (1.5pt);
            \filldraw (0.78,0.78) circle (1.5pt);
            \filldraw (1.5,1.5) circle (1.5pt);
            \filldraw (2.25,2.25) circle (1.5pt);
    
            \node at (2.5,2.25) {$a$};
            \node at (1.75,1.5) {$b$};
            \node at (1,0.75) {$c_2$};
            \node at (0.5,0.75) {$c_1$};
            \node at (0.25,0) {$d$};
    
            \draw (-0.25,-0.25) -- (2.5,2.5);
            \node (M) at (2,0) {$SZF(G_1)$};
        \end{scope}
    \end{tikzpicture}
\end{figure}

Similar to SZF-matroidal, when the meaning is clear, we refer to such matroids as \emph{realizable}. Observe that, for a given matroidal graph $G$, we get that SZF(G) is unique \cite{fickes}. For a given matroid $M$, however, there is the possibility of a spectrum of matroidal graphs whose corresponding matroid is $M$. Two matroidal graphs with isomorphic SZF matroids are depicted in Figure \ref{F.SZF graph matroid}.

\begin{figure}
    \centering
    \begin{tikzpicture}
        \begin{scope}
            
        \end{scope}
        \begin{scope}
            
        \end{scope}
        \begin{scope}
            
        \end{scope}
    \end{tikzpicture}
    \caption{A realizable matroid geometric representation(left) and two matroidal graphs(right) who correspond to the matroid}
    \label{F.realizableSpectra}
\end{figure}

Note that the graph in Figure \ref{SZF graph} is actually \textit{not} matroidal; if you initially color the two vertices on the center vertical line, then no extra vertices are filled by the algorithm, thus violating the Mac Lane - Steinitz exchange property.

% \begin{pfeil-stblock}
% We can geometrically represent matroids in arbitrary space by plotting elements of the matroid in relation to each other to describe the dependencies between elements, since matroids generalize the notion of independence. 
% \end{pfeil-stblock}

Matroids were initially conceived as mathematical objects that capture the abstract notion of linear independence \cite{oxley2}. Naturally, matroids can be visualized as collections of points in space whose linear dependencies correspond to matroid closures. We produce a geometric representation of a given matroid $M = (E,{\rm cl})$ by plotting points such that, for any set $S\subseteq E$ we get that $x \in {\rm cl}(S)$ if and only if $x$ is represented in the geometric space spanned by $S$. Here, we mean span in the linear algebraic sense, although matroids may be depicted geometrically in non-Euclidean space. In those cases, an analogous interpretation of span in sufficient for understanding the geometric representations.

For example, Figure \ref{F.SZF graph matroid} shows two graphs $G_1$ and $G_2$ and the geometric representation of $SZF(G_1) \cong SZF(G_2)$. We will take the convention of drawing graphs with large open vertices and drawing geometric representations of matroids with smaller closed points to help differentiate them.

Looking at the geometric representation of the matroid in Figure \ref{F.SZF graph matroid}, there appears to be two points in the same spot. We call these  \emph{copunctal points}, and, in this case, they correspond to the vertex pair of $c_1$ and $c_2$. Since they are copunctal in the matroid, this implies that only one needs to be filled for the other to be forced. Similarly, the points $a,b,c_1$ and $d$ are collinear, which implies we need to fill two points to have the rest filled by SZF. 

In general, for some graph $G$, in a matroid geometric representation of $SZF(G)$, a set of copunctal points indicates that we need only fill one of the associated vertices in order to force the others by SZF. Similarly, a set of collinear points, indicates that we need only fill two of the associated vertices in order to force the rest by SZF, and for a set of coplanar points, we need only fill three of the associated vertices in order to force the rest by SZF. This pattern continues for higher dimensions.

% \begin{pfeil-stblock}
% , and, additionally this pattern corresponds to the rank of a component of a matroid, or even the rank of the matroid itself; a line has rank-2, a plane of rank-3, etc.
% \end{pfeil-stblock}

% \begin{pfeil-stblock}
% Note the following key terms that will be used throughout the discussion:
% \end{pfeil-stblock}

We will use the following definitions throughout the remainder of the paper. While these definitions can be found in \cite{oxley}, we rephrase them here in terms of matroid closure. For each of them, assume $M=(E,{\rm cl})$ is a matroid and $X \subseteq E$.

% \begin{pfeil-stblock}
% \begin{definition}[Rank]
%     The rank of a matroid $(E,\mathcal{I})$ is the cardinality of the smallest subset $X\subseteq E$ such that ${\rm cl}(X)=E$.
% \end{definition}

% So, the rank of the matroid is necessarily the largest rank of any subset of the matroid.
% \end{pfeil-stblock}

\begin{definition}[Rank]
    Let $X'\subseteq X$ be a minimum-sized subset of $X$ such that ${\rm cl}(X') = {\rm cl}(X)$. We say that the \emph{rank of $X$} is the cardinality of $X'$, and we denote the rank of $X$ by $r(X)$. Further, we define the \emph{rank of $M$} to be $r(E)$.
\end{definition}

\begin{definition}[Flat]
    The set $X$ is a \emph{flat} if and only if ${\rm cl}(X)=X$
\end{definition}

For example, there are five flats in Figure \ref{F.SZF graph matroid}: the sets $\{a,b,c_1,c_2,d\}$, $\{c_1,c_2\}$, $\{a\}$, $\{b\}$, and $\{d\}$. In the work that follows, a specific kind of flat called a \emph{hyperplane} plays a pivotal role.

\begin{definition}[Hyperplane]
    The set $X$ is a \emph{hyperplane of $M$} if and only if $X$ is a flat and $r(X) = r(M) - 1$.
\end{definition}

As stated above, matroids capture the notion of linear independence. A formal description of this is provided in our next definition, and then a notable kind of dependent set is defined.

\begin{definition}[Dependence]
    The set $X$ is \emph{dependent} if and only if $|X|>r(X)$. If $X$ is not dependent, then it is \emph{independent}.
\end{definition}

\begin{definition}[Circuit]
    The set $X$ is a \emph{circuit} if and only if $|X|=r(X)+1$.
\end{definition}

In other words, a circuit is a minimally dependent set; for example, a 3-point line or 4-point plane. The set $\{c_1,c_2\}$ is a circuit in Figure \ref{F.SZF graph matroid}. It should be noted that matroids can be equivalently defined in terms of their independent sets or their circuits, in addition to a variety of other ways, as in Chapter 1 of \cite{oxley}. When it is useful, we will define a matroid $M$ as $(E,\mathcal{I})$, where $E$ is its ground set and $\mathcal{I}$ is the collection of independent subsets of $E$.

Finally, we introduce a theorem from \cite{trio} with a useful corollary that will be used frequently throughout the arguments that follow.

\begin{theorem}[Circuit-Flat Neighborhoods]
    Let $M=(E,{\rm cl})$ be an SZF realizable matroid. If a subset $X\subseteq E$ is a circuit flat of $M$, then $X$ appears as the neighborhood of some vertex in any graph that realizes $M$.
    \label{circuit flats}
\end{theorem}

\begin{corollary}
    If a given matroid has more neighborhoods to encode within a graph than elements, then it is not SZF-realizable.
    \label{suburban excess}
\end{corollary}

\section{Affine Matroids and Affine Geometries}

\subsection{Construction}

Before we discuss affine matroids, we must first define affine independence. The definition of affine independence resembles standard linear independence, but includes an extra condition. Our notation follows \cite{oxley}, where $V(m,\mathbb{F})$ denotes the vector space in $m$ dimensions over some field $\mathbb{F}$ and vectors are denoted $\vec{v}$. When $\mathbb{F} \cong GF(q)$ for some prime power $q$, we denote $V(m,\mathbb{F})$ as simply $V(m,q)$. Recall that a multiset is a set in which the same element may appear more than once.

\begin{definition}[Affine Independence]
    Given a multiset $\{\vec{v}_1,\vec{v}_2,\dots , \vec{v}_k\}=A\subseteq V(m,\mathbb{F})$, we say that vectors in $A$ are \emph{affinely dependent} if the following are true:
    \begin{enumerate}
        \item $\exists~ a_1,a_2,\dots,a_k\in\mathbb{F}$ that are not all zero such that $\sum\limits_{i=1}^{k} a_i\vec{v}_i = \vec{0}$; and
        \item $\sum\limits_{i=1}^{k} a_i = 0$.
    \end{enumerate}
    A multiset of vectors $A$ is \emph{affinely independent} if it is not affinely dependent.
    \label{affine independence}
\end{definition}

\sloppy
Equivalently, the multiset $\{\vec{v}_1,\vec{v}_2,\dots , \vec{v}_k\}$ is affinely independent in $V(m,\mathbb{F})$ if $\{(1,\vec{v}_1),(1,\vec{v}_2),\dots , (1,\vec{v}_k)\}$ is linearly independent in $V(m+1,\mathbb{F)}$. This is due to the leading $1$ in each vector preserving condition $(2)$ of definition \ref{affine independence}. This fact will be used later in building affine geometries.

The following proposition (1.5.1, \cite{oxley}) establishes the \emph{affine matroid}

\begin{proposition}
\label{P.affineMatroid}
    Suppose that $E$ is a set that labels a multiset of elements from $V(m,\mathbb{F})$. Let $\mathcal{I}$ be the collection of subsets $X$ of $E$ such that $X$ labels an affinely independent subset of $V(m,\mathbb{F})$. Then $(E,\mathcal{I})$ is a matroid.
\end{proposition}

If $M$ is a matroid as in \ref{P.affineMatroid}, then we call $M$ an \emph{affine matroid}. In this paper, we focus on a subset of affine matroids, called \emph{affine geometries}.

\begin{definition}[Affine Geometry]
    Let $M = (E,\mathcal{I})$ be an affine matroid over $V(m,\mathbb{F})$. If $E$ is a maximum-sized subset of the elements of $V(m,\mathbb{F})$ such that the elements of $E$ are pairwise affinely independent, then $M$ is called an \emph{affine geometry}, and is labeled $AG(n,q)$.
\end{definition}

\begin{example}[Construction of $AG(2,2)$]
\label{E.affineConstruction}
    We want to construct the affine geometry $AG(2,2)$, so $n=q=2$. Thus we need to build the affine matroid over $V(2,2)$. But the affine independence over $V(2,2)$ is implied by linear independence over $V(3,2)$ with an appended leading 1 in each column vector. So, consider the following matrix with a top row of ones to satisfy the affine condition, and each potential vector of $V(2,2)$ in the remaining rows:
    \begin{align}
        \begin{bmatrix}
        1 & 1 & 1 & 1\\
        0 & 1 & 0 & 1\\
        0 & 0 & 1 & 1
        \end{bmatrix}
    \end{align}
    Then, labeling each column yields a set $E=\{a,b,c,d\}$ such that
    \begin{align}
        a =
        \begin{pmatrix}
        1\\
        0\\
        0
        \end{pmatrix},
        b =
        \begin{pmatrix}
        1\\
        1\\
        0
        \end{pmatrix},
        c =
        \begin{pmatrix}
        1\\
        0\\
        1
        \end{pmatrix},
        d =
        \begin{pmatrix}
        1\\
        1\\
        1
        \end{pmatrix}.
    \end{align}
    So $\mathcal{I}$ is a collection of subsets $X\subseteq E$ that label a linearly independent subset of $V(3,2)$, and therefore $(E,\mathcal{I})$ is an affine matroid, specifically the affine geometry $AG(2,2)$.
\end{example}

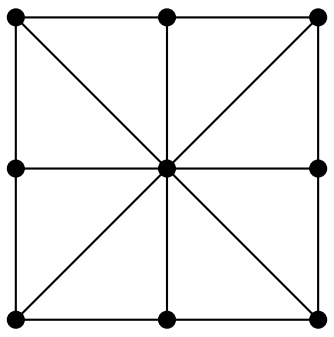
\begin{figure}[h]
    \centering
    \caption{Geometric representation of $AG(2,3)$}
    \vspace{5pt}
    \label{ag23}
    \begin{tikzpicture}
        \draw[step=1cm] (0,0) grid (2,2);

        \foreach \x in {0,1,2}
            \foreach \y in {0,1,2}
                \filldraw (\x,\y) circle (1.5pt);

        \draw (0,0) -- (2,2);
        \draw (0,2) -- (2,0);

    \end{tikzpicture}
\end{figure}

The columns of a matrix defining $AG(n,q)$, constructed as in Example \ref{E.affineConstruction}, are vectors in $\mathbb{R}^{n+1}$; however, we may suppress the leading $1$'s in each vector and represent the matroid in $\mathbb{R}^n$. In such a representation, dependent sets are denoted as lines connecting each element, as seen in Figure \ref{ag23}. We will refer to these lines as \emph{dependency lines}.

\begin{figure}[h]
    \centering
    \caption{Geometric representation of $AG(2,2)$}
    \vspace{5pt}
    \label{ag22}
    \begin{tikzpicture}

    \if{false}
        % Draw the cube edges
        \draw (0,0,0) -- (1,0,0);
        \draw (0,0,0) -- (0,1,0);
        \draw (1,0,0) -- (1,1,0);        
        \draw (0,1,0) -- (1,1,0);
    \fi
       
        \filldraw (0,0,0) circle (1.5pt);
        \filldraw (1,0,0) circle (1.5pt);
        \filldraw (0,1,0) circle (1.5pt);
        \filldraw (1,1,0) circle (1.5pt);
        
        % Optional axis labels
        %\node[below left] at (0,0,0) {$0$};
        %\node[below] at (1,0,0) {$x$};
        %\node[left] at (0,1,0) {$y$};
        %\node[above] at (0,0,1) {$z$};
        
    \end{tikzpicture}

\end{figure}


We can repeat this process for $AG(2,3)$ to yield a geometric representation seen in Figure \ref{ag23}.

Note that not all of the dependency lines are depicted in Figure \ref{ag23}. In particular, these omitted dependency lines correspond to twisted hyperplanes within the geometry. The omitted dependency lines are not essential to the arguments that follow, and thus have been removed so as to add clarity to the figures.

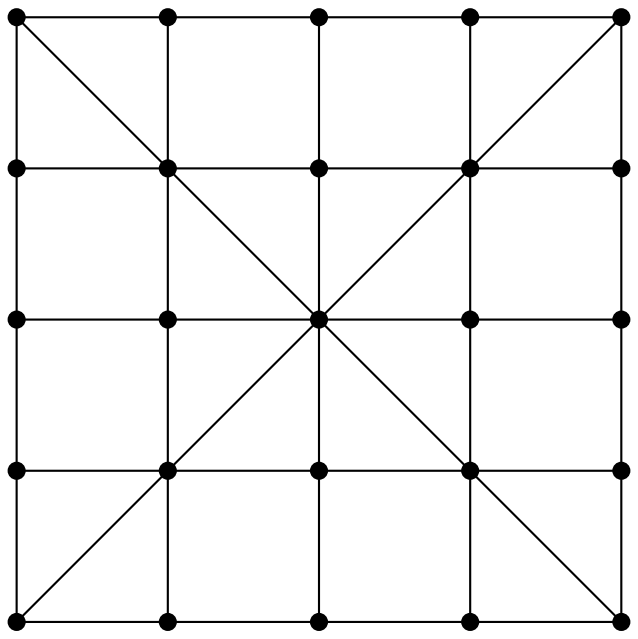
\begin{figure}[h]
    \centering
    \caption{Geometric representation of $AG(2,5)$}
    \vspace{5pt}
    \label{ag25}
    \begin{tikzpicture}
        \draw[step=1cm] (0,0) grid (4,4);

        \foreach \x in {0,1,2,3,4}
            \foreach \y in {0,1,2,3,4}
                \filldraw (\x,\y) circle (1.5pt);

        \draw (0,0) -- (4,4);
        \draw (0,4) -- (4,0);

    \end{tikzpicture}
\end{figure}

In general, $AG(2,q)$ may be depicted by a $q \times q$ grid of points with dependencies along the rows, columns, and diagonals. Figure \ref{ag25} shows $AG(2,5)$, with most diagonal dependency lines omitted. Note that each dependency line in $AG(2,q)$ has exactly $q$ elements. 

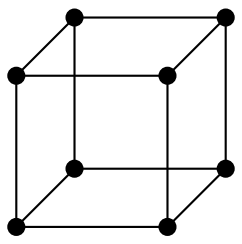
\begin{figure}[h]
    \centering
    \caption{Geometric representation of $AG(3,2)$}
    \vspace{5pt}
    \label{ag32}
    \begin{tikzpicture}
    
        % Draw the cube edges
        \draw (0,0,0) -- (1,0,0);
        \draw (0,0,0) -- (0,1,0);
        \draw (0,0,0) -- (0,0,1);
        
        \draw (1,0,0) -- (1,1,0);
        \draw (1,0,0) -- (1,0,1);
        
        \draw (0,1,0) -- (1,1,0);
        \draw (0,1,0) -- (0,1,1);
        
        \draw (0,0,1) -- (1,0,1);
        \draw (0,0,1) -- (0,1,1);
        
        \draw (1,1,0) -- (1,1,1);
        \draw (1,0,1) -- (1,1,1);
        \draw (0,1,1) -- (1,1,1);
    
        \filldraw (0,0,0) circle (1.5pt);
        \filldraw (1,0,0) circle (1.5pt);
        \filldraw (0,1,0) circle (1.5pt);
        \filldraw (1,1,0) circle (1.5pt);
        \filldraw (0,0,1) circle (1.5pt);
        \filldraw (1,0,1) circle (1.5pt);
        \filldraw (0,1,1) circle (1.5pt);
        \filldraw (1,1,1) circle (1.5pt);
        
        % Optional axis labels
        %\node[below left] at (0,0,0) {$0$};
        %\node[below] at (1,0,0) {$x$};
        %\node[left] at (0,1,0) {$y$};
        %\node[above] at (0,0,1) {$z$};
        
    \end{tikzpicture}
\end{figure}

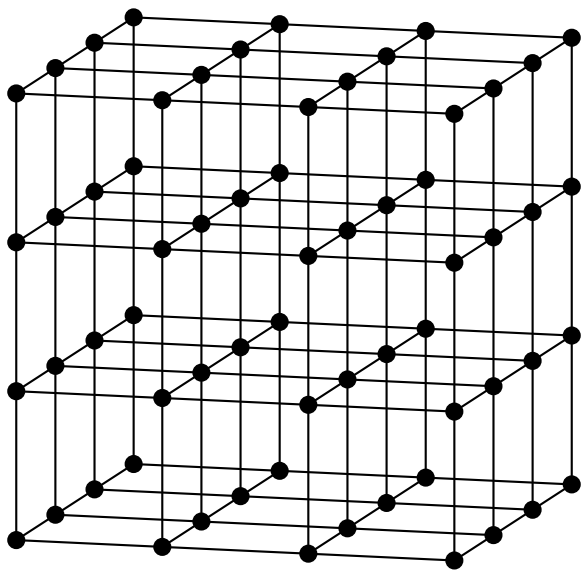
\begin{figure}[h]
    \centering
    \caption{Geometric representation of $AG(3,4)$}
    \vspace{5pt}
    \label{ag34}
    \begin{tikzpicture}[tdplot_main_coords]
        
        \foreach \x in {0,1,2,3}
            \foreach \y in {0,1,2,3}
                \foreach \z in {0,1,2,3}
                    \filldraw (\x,\y,\z) circle (1.5pt);

        \foreach \x in {0,1,2,3}
            \foreach \y in {0,1,2,3}
                \draw (\x,\y,0) -- (\x,\y,3);

        \foreach \y in {0,1,2,3}
            \foreach \z in {0,1,2,3}
                \draw (0,\y,\z) -- (3,\y,\z);
                
        \foreach \x in {0,1,2,3}
            \foreach \z in {0,1,2,3}
                \draw (\x,0,\z) -- (\x,3,\z);

    \end{tikzpicture}
\end{figure}

We can follow similar procedures to generate representations of affine geometries $AG(3,q)$ as seen in Figures \ref{ag32} and \ref{ag34}. 

\tdplotsetmaincoords{80}{105}

Similar to $AG(2,q)$, representations of $AG(3,q)$ continue in a pattern. These appear as $q\times q\times q$ grids of points with dependencies along the rows, columns, lengths, and diagonals. See Figures \ref{ag32} and \ref{ag34} for examples. As with the representations of $AG(2,q)$, many dependency lines have been omitted for simplicity.

\subsection{Properties}

Now that we can construct the affine geometries, we can discuss some of their properties, most of which are taken from \cite{oxley}. In these properties, uniform matroids are introduced, and will be useful in the results that follow. For convenience, we define them here.

\begin{definition}
    A rank $r$ matroid on $n$ elements is called \emph{uniform} if every set of at most $r$ elements is independent. We denote such a matroid as $U_{r,n}.$
\end{definition}

\begin{theorem}[Properties of Affine Geometries]
\label{T.properties}
    For a matroid $M\cong AG(n,q)$, the following statements are true:
    \begin{enumerate}
        \item $M$ has rank $n+1$,
        \item for $n\geq 0$, then $M$ has $q^{n}$ elements,
        \item $AG(1,q)$ is isomorphic to the uniform matroid $U_{2,q}$,
        \item the rank-$k$ flats of $AG(n,q)$ are isomorphic to $AG(k-1,q)$, and
        \item the number of rank-$k$ flats of $AG(n,q)$ is
        \begin{align*}
            q^{r-k}\frac{(q^{r-1}-1)(q^{r-1}-q)\cdots(q^{r-1}-q^{k-2})}{(q^{k-1}-1)(q^{k-1}-q)\cdots(q^{k-1}-q^{k-2})}.
        \end{align*}
    \end{enumerate}
\end{theorem}

We introduce a theorem from \cite{gordon} that will be useful in the proof of the main result.

\begin{theorem}(Sch\"onheim Bound)
    \label{T.schonheim}
    Let the covering number $C(v,k,t)$ denote the smallest number of $k$-subsets of a $v$-set that cover all $t$-subsets, where $v\geq k\geq t$. Then the Sch\"onheim bound for $C(v,k,t)$ is a lower bound
    \begin{align*}
        C(v,k,t)\geq\left\lceil\frac{v}{k}C(v-1,k-1,t-1)\right\rceil=\left\lceil\frac{v}{k}\left\lceil\frac{v-1}{k-1}\cdots\left\lceil\frac{v-t+1}{k-t+1}\right\rceil\cdots\right\rceil\right\rceil.
    \end{align*}
\end{theorem}

Then, to encode a line of $q$ elements, we can use a covering number $C(q,3,2)$. The Sch\"onheim lower bound corresponds to a lower bound for the number of neighborhoods needed to encode the line.

\section{Affine Geometry SZF-realizability}

Next, we present our main theorem.

\begin{theorem}[Affine Geometry SZF-Realizability]
    The matroid $AG(n,q)$ is only SZF-realizable for the following $(n,q)$ pairs: $(1,2),(1,3),(1,4),(1,5),(2,2)$.
    \label{affine realizability}
\end{theorem}

In order to facilitate the proof of this theorem, we first establish a handful of lemmas.

\begin{lemma}
    The matroids $AG(-1,q)$ and $AG(0,q)$ are SZF-realizable for all $q$.
\end{lemma}

\begin{proof}
    Let $M_1= AG(-1,q)$. Then the ground set of $M_1$ is empty, so it is trivially realizable.\\ Let $M_2=AG(0,q)$. Then the $r(M_2)=1$, and the geometric representation is a single point. The graph realization of this is a single vertex with no edges.
\end{proof}

\begin{lemma}
    The matroid $AG(1,q)$ is only SZF-realizable for $q\leq5$.
    \label{lem:ag1q}
\end{lemma}

\begin{proof}
    By Theorem \ref{T.properties}, we have that $AG(1,q)\cong U_{2,q}$. Pre-print work by Campbell, Na, and Pfeil \cite{campbellNa} showed that $U_{2,q}$ is only realizable for $q\leq 6$. But $GF(6)$ is undefined, so we have that $AG(1,q)$ is only SZF-realizable for $q\leq5$.
\end{proof}

\begin{lemma}
    The matroid $AG(n,2)$ is only SZF-realizable for $-1 \leq n \leq 2$.
    \label{lem:agn2}
\end{lemma}

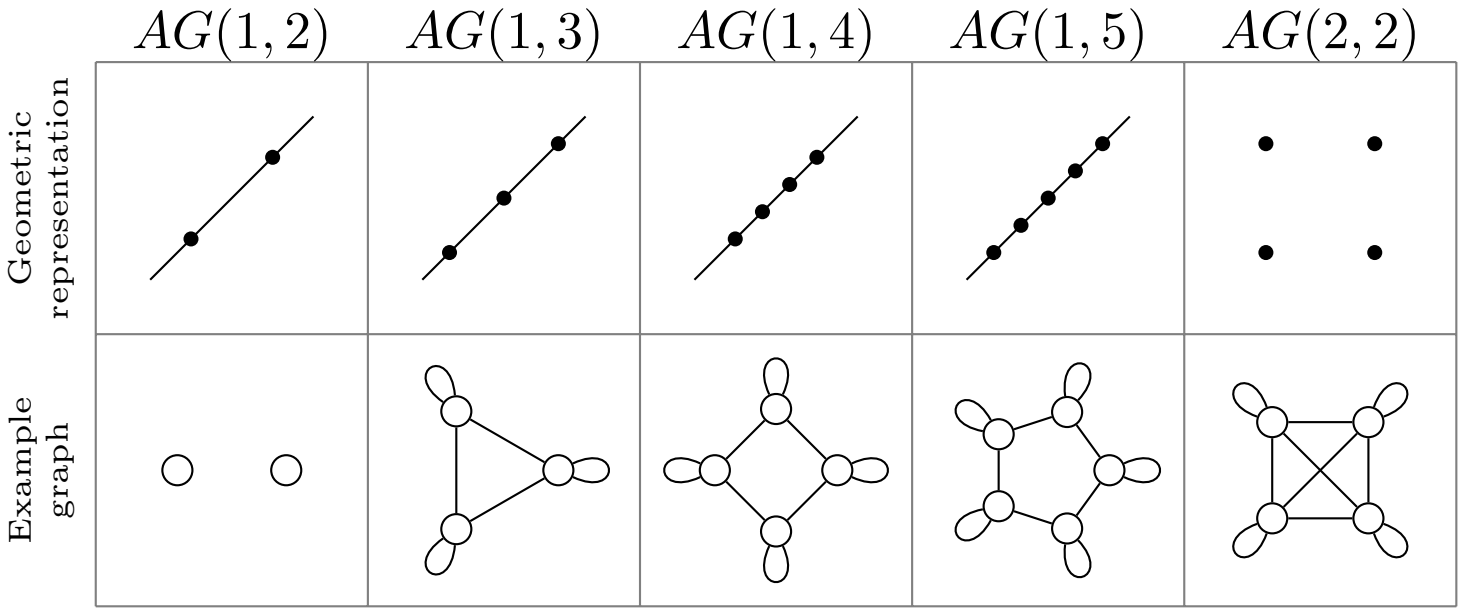
\begin{figure}
    \centering
    \caption{Non-trivial SZF-realizable affine geometries and example corresponding graphs}
    \begin{tikzpicture}[scale=0.9, n/.style={circle, draw=black, inner sep=2pt}, dot/.style={circle, fill=black, inner sep=1pt}]
    
        \draw[step=2cm,gray,thin] (0,0) grid (10,4);
        
        \draw (1,4.2) node {$AG(1,2)$};
        \draw (3,4.2) node {$AG(1,3)$};
        \draw (5,4.2) node {$AG(1,4)$};
        \draw (7,4.2) node {$AG(1,5)$};
        \draw (9,4.2) node {$AG(2,2)$};

        \node[rotate=90,align=center,font=\tiny] at (-0.4,1) {Example \\ graph};       \node[rotate=90,align=center,font=\tiny] at (-0.4,3) {Geometric \\ representation};

        \node[n] at (0.6,1) {};
        \node[n] at (1.4,1) {};

        \begin{scope}
            % Parameters
            \def\n{3}             % Number of vertices
            \def\r{0.5}             % Radius
            \def\cx{2.9}            % Center x-coordinate
            \def\cy{1}            % Center y-coordinate
        
            % Draw unfilled vertices
            \foreach \i in {1,...,\n} {
                \node[n] (\i) at ({\cx+\r*cos(360*\i/\n)},{\cy+\r*sin(360*\i/\n)}) {};
            }
            \foreach \i in {1,...,\n} {
                \pgfmathsetmacro{\angle}{360*(\i)/\n}
                \pgfmathtruncatemacro{\next}{mod(\i,\n)+1}
                \draw (\i) -- (\next);
                \draw (\i) edge[
                    loop,
                    out=\angle+25,
                    in=\angle-25,
                    looseness=10
                ] (\i);
            }
    
        \end{scope}

        \begin{scope}
            % Parameters
            \def\n{4}             % Number of vertices
            \def\r{0.45}             % Radius
            \def\cx{5}            % Center x-coordinate
            \def\cy{1}            % Center y-coordinate
        
            % Draw unfilled vertices
            \foreach \i in {1,...,\n} {
                \node[n] (\i) at ({\cx+\r*cos(360*\i/\n)},{\cy+\r*sin(360*\i/\n)}) {};
            }
            \foreach \i in {1,...,\n} {
                \pgfmathsetmacro{\angle}{360*(\i)/\n}
                \pgfmathtruncatemacro{\next}{mod(\i,\n)+1}
                \draw (\i) -- (\next);
                \draw (\i) edge[
                    loop,
                    out=\angle+25,
                    in=\angle-25,
                    looseness=10
                ] (\i);
            }
    
        \end{scope}

        \begin{scope}
            % Parameters
            \def\n{5}             % Number of vertices
            \def\r{0.45}             % Radius
            \def\cx{7}            % Center x-coordinate
            \def\cy{1}            % Center y-coordinate
        
            % Draw unfilled vertices
            \foreach \i in {1,...,\n} {
                \node[n] (\i) at ({\cx+\r*cos(360*\i/\n)},{\cy+\r*sin(360*\i/\n)}) {};
            }
            \foreach \i in {1,...,\n} {
                \pgfmathsetmacro{\angle}{360*(\i)/\n}
                \pgfmathtruncatemacro{\next}{mod(\i,\n)+1}
                \draw (\i) -- (\next);
                \draw (\i) edge[
                    loop,
                    out=\angle+25,
                    in=\angle-25,
                    looseness=10
                ] (\i);
            }
    
        \end{scope}

        \begin{scope}
            % Parameters
            \def\n{4}             % Number of vertices
            \def\r{0.5}             % Radius
            \def\cx{9}            % Center x-coordinate
            \def\cy{1}            % Center y-coordinate
        
            % Draw unfilled vertices
            \foreach \i in {1,...,\n} {
                \node[n] (\i) at ({\cx+\r*cos((360*\i/\n)+45)},{\cy+\r*sin((360*\i/\n)+45)}) {};
            }
            \foreach \i in {1,...,\n} {
                \pgfmathsetmacro{\angle}{(360*(\i)/\n)+45}
                \pgfmathtruncatemacro{\next}{mod(\i,\n)+1}
                \draw (\i) -- (\next);
                \draw (\i) edge[
                    loop,
                    out=\angle+25,
                    in=\angle-25,
                    looseness=10
                ] (\i);
            }
            \draw (1) -- (3);
            \draw (2) -- (4);
    
        \end{scope}

        \foreach \i in {0,...,3} {
        \draw (\i*2+0.4,2.4) -- (\i*2+1.6,3.6);
        }

        \node[dot] at (0.7,2.7) {};
        \node[dot] at (1.3,3.3) {};

        \node[dot] at (2.6,2.6) {};
        \node[dot] at (3.4,3.4) {};
        \node[dot] at (3,3) {};

        \node[dot] at (4.7,2.7) {};
        \node[dot] at (4.9,2.9) {};
        \node[dot] at (5.1,3.1) {};
        \node[dot] at (5.3,3.3) {};

        \node[dot] at (7,3) {};
        \node[dot] at (6.8,2.8) {};
        \node[dot] at (6.6,2.6) {};
        \node[dot] at (7.2,3.2) {};
        \node[dot] at (7.4,3.4) {};

        \node[dot] at (8.6,2.6) {};
        \node[dot] at (8.6,3.4) {};
        \node[dot] at (9.4,2.6) {};
        \node[dot] at (9.4,3.4) {};

    \end{tikzpicture}
    \label{fig:geometry+graph pairs}
\end{figure}

\begin{proof}
    Consider $M=AG(n,2)$. Then $M$ has $2^n$ elements and rank $r=n+1$. Since the rank-3 flats of $M$ are isomorphic to $AG(2,2)$ by Theorem \ref{T.properties}, they are each $4$-point planes, and therefore are also circuit flats. Let $c$ be the number of circuit flats of $M$. By Theorem \ref{T.properties}, we know $c\geq\frac{(2^n-1)(2^{n-1}-1)}{3}$. By Theorem \ref{circuit flats}, each of these circuit flats must appear as the neighborhood of some vertex in any graph that realizes $M$, so, by Corollary \ref{suburban excess}, we know $c\leq 2^n$. But the inequality only holds for $n\leq2$. Graphs realizing $AG(n,2)$ for $-1\leq n \leq 2$ are provided in Figure \ref{fig:geometry+graph pairs}.
\end{proof}

\begin{lemma}
    The matroid $AG(2,q)$ is not SZF-realizable for $q\geq 3$.
    \label{lem:ag2q}
\end{lemma}

\begin{proof}
    Let $M=AG(2,q)$. Then $M$ is rank 3, has $q^2$ elements, and there are $h=\frac{q(q^2-1)}{q-1} = q^2+q$ hyperplanes in $M$, by Theorem \ref{T.properties}. Since $M$ is rank $3$, these hyperplanes are rank $2$, and each has $q$ elements. By Theorem \ref{T.schonheim}, to encode each hyperplane into a graph, we need at least $c=C(q,3,2)\geq\left\lceil\frac{q}{3}\left\lceil\frac{q-1}{2}\right\rceil\right\rceil$ neighborhoods per hyperplane, and since these hyperplanes intersect pairwise in at most one element, each of these neighborhoods is distinct. Observe that $c \geq 1$ when $q \geq 3$. In that case, we get $hc \geq (q^2 + q)\cdot 1 \geq q^2$. So, by Corollary \ref{suburban excess}, the matroid $M$ is not SZF-realizable.
\end{proof}

Note that the above argument does not apply to $AG(2,2)$ due to the restriction that for $C(v,k,t)$, we must have that $v\geq k\geq t$. Additionally $AG(2,2)$ can be realized to be the graph $K_4$ with loops on each vertex. This suggests that $AG(2,2)$ is something of a limiting graph, since its graph representation admits no additional edges.

\begin{lemma}
    The matroid $AG(n,q)$ is not SZF-realizable for $n\geq2,q\geq 3$.
    \label{lem:agnq}
\end{lemma}

\begin{proof}
    Consider $AG(n,q),n\geq2,q\geq3$. We have shown that $AG(2,q)$ is not SZF-realizable. Assume for sake of induction that $M_k=AG(k,q),k\geq2$ is not SZF-realizable. So we consider the $k+1$ case of $M_{k+1}=AG(k+1,q)$. Then, $M_{k+1}$ has $q$ disjoint hyperplanes isomorphic to $M_k$. Since $M_k$ already has an excess of neighborhoods to encode, and the disjoint hyperplanes span the elements of $M_{k+1}$, then $M_{k+1}$ also has an excess of neighborhoods to encode. So $M_{k+1}$ is not SZF-realizable.
\end{proof}

\begin{figure}[!h]
    \centering
    \caption{Affine Geometries $AG(n,q)$}
    \label{agchart}
    \begin{tikzpicture}[scale=1]
        \draw[step=1cm,gray,thin] (-1.9,-1.9) grid (3.9,4.9);
    
        \draw (-1.3,-1.7) node {$n$};
        \draw (-1.7,-1.3) node {$q$};
        \draw[gray] (-1.9,-1.9) -- (-1,-1);
        
        \foreach \x in {1,2,3,4}
        \draw (\x-1.5,-1.5 cm) node {$\x$};
        \draw (3.5,-1.5) node {$\cdots$};
    
        \foreach \y in {2,3,4,5}
        \draw (-1.5,\y - 2.5) node {$\y$};
    
        \draw (-1.5, 3.5) node {$7$};
        \draw (-1.5, 4.6) node {$\vdots$};
    
        \foreach \y in {2,3,4,5}
        \draw (-0.5,\y - 2.5) node {$\checkmark$};
    
        \draw (0.5, -0.5) node {$\checkmark$};
        
        \draw[green!50!black] (-0.5, 3.5) node {\ding{53}};
        \draw[green!50!black,->,thick] (-0.5, 4.3) -- (-0.5, 4.6);
    
        \draw[blue!70!white] (0.5, 0.5) node {\ding{53}};
        \draw[blue!70!white,->,thick] (0.5, 1.4) -- (0.5, 4.6);
    
        \foreach \p in {0,1,2,3,4}
        \draw[blue!50!red,->,thick] (1.4, 0.5+\p) -- (3.6, 0.5+\p);
    
        \draw[red] (1.5, -0.5) node {\ding{53}};
        \draw[red,->,thick] (2.4,-0.5) -- (3.6,-0.5);

    \end{tikzpicture}
\end{figure}
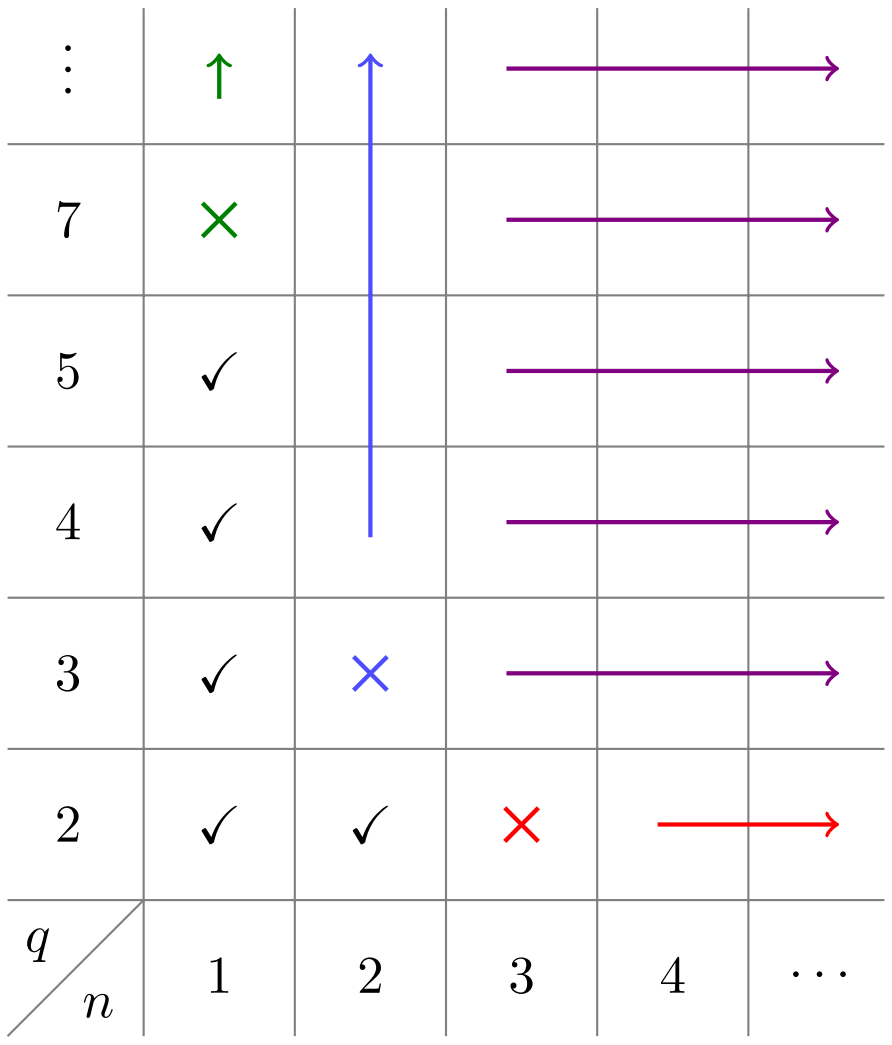

Thus we have that Theorem \ref{affine realizability} is true by Lemmas \ref{lem:ag1q}, \ref{lem:agn2}, \ref{lem:ag2q}, and \ref{lem:agnq}. This result is visualized by the chart in Figure \ref{agchart}, where green corresponds to Lemma  \ref{lem:ag1q}, red to \ref{lem:agn2}, blue to \ref{lem:ag2q}, and purple to \ref{lem:agnq}. The non-trivial SZF-realizable affine geometries' geometric representations and example corresponding graphs are also shown in Figure \ref{fig:geometry+graph pairs}.

\if{false}
\section{Further Discussion and Inquiry}

The methods used in this paper raise questions about other potential limiting factors in the realizability of matroids. Particularly, does the existence of certain matroid structures such as $U_{2,7}$ or $AG(2,2)$ as a sub-structure imply that the overall matroid isn't relizable?

Alternatively, we could consider attempting to find methods to increase the number of elements in a given non-realizable affine geometry \textit{without} increasing the number of neighborhoods to potentially build an SZF-realizable matroid. 

Additionally, we could likely use similar methods to determine the realizability of the class of projective geometry matroids, similar to that of the Fano plane $F_7=PG(2,2)$. However, this has yet to be investigated.

Overall, this investigations builds significant intuition on how the complexity of a matroid affects the potential SZF-realizability of said matroid, supporting the idea that there is staggeringly small number of SZF-realizable matroids.
\fi

\end{document}